\documentclass[12pt,a4paper]{amsart}

\usepackage[stable]{footmisc}
\usepackage[utf8]{inputenc}
\usepackage{graphicx}
\usepackage{amsmath}
\usepackage{amsfonts}
\usepackage{amssymb}
\usepackage{amsthm}
\usepackage[margin=2cm]{geometry}
\usepackage[utf8]{inputenc}
\usepackage{amsmath}
\usepackage{amsfonts}
\usepackage{amssymb}
\usepackage{amsthm}
\usepackage{geometry}
\usepackage{tikz}
\usetikzlibrary{shapes.geometric}
\usepackage{mathtools}
\usepackage[dvipsnames]{xcolor}
\usepackage{url}
\usepackage{enumitem}
\usepackage{float}
\usepackage{graphicx}
\usepackage[dvipsnames]{xcolor}
\usepackage{multirow}
\usepackage[hypertexnames=false]{hyperref}
\newcommand{\RR}{\mathbb{R}}

\newcommand{\eps}{\varepsilon}

\newcommand{\dd}{\mathrm{d}}

\newcommand{\BB}{\mathcal{B}}
\newcommand{\TT}{\mathcal{T}}

\newtheorem{theorem}{Theorem}[section]

\newtheorem{proposition}[theorem]{Proposition}
\newtheorem{lemma}[theorem]{Lemma}

\theoremstyle{definition}

\newtheorem{remark}[theorem]{Remark}
\numberwithin{equation}{section}

\usepackage[backend=bibtex,firstinits=true,style=numeric,citestyle=numeric, doi=false,isbn=false,url=false,eprint=false,maxbibnames=99]{biblatex}
	\title{Finite Element Approximation of the Hardy constant: the critical case}
\author[A.~Dima]{ANDREEA DIMA}
	\address[A.~Dima]{``Simion Stoilow''  Institute of Mathematics of the Romanian Academy, 21 Calea Grivi\c{t}ei Street, 010702, Bucharest, Romania}
\email{andreeadima21\@@{}gmail.com}
\begin{document}
\begin{abstract}
Our aim is to establish a sharp series estimate for the discrete optimal constant of the critical Hardy inequality in dimension $N\geq 2$, thus answering an open question posed by L. I. Ignat, E. Zuazua and their collaborators in \cite{liviuignat2024} and \cite{ignatdcds}. The convergence rates that we establish take place for the Galerkin approximation with piecewise linear elements, when the computations are carried out in a bounded, convex and smooth domain containing the origin, for which we employ a quasi-uniform and regular mesh. Even though this constant is not attained in the natural Sobolev space $W_0^{1,N}$, our main result establishes an explicit, sharp and dimension-independent rate of convergence proportional to $\sum_{j=2}^{m} X^2_2(h)\dots X^2_j(h)$. The analysis combines an improvement to the critical Hardy inequality with a series remainder term involving the functions $(X_k)_{k\geq 1}$, properties of finite element spaces and refined approximation estimates for critical Hardy-type singular radial functions that are minimizing sequences. 
\end{abstract}
\maketitle
\section{Introduction}
In this paper we address an open question raised in \cite{liviuignat2024} and \cite{ignatdcds} regarding the finite element approximation of the optimal constant in the critical Hardy inequality in dimension $N\geq 2$(\cite[Theorem 1.3]{adimurthi2002})
\begin{equation}
\label{eq:critical-Hardy-inequality}
\int_{\Omega} |Du(x)|^N \, \dd x\geq \lambda_N \int_{\Omega} \frac{|u(x)|^N}{|x|^N} X^N_1\left(\frac{|x|}{R_0}\right) \, \dd x,
\end{equation}
where $\Omega\subset \RR^N$ is a bounded domain that contains the origin, $u\in W_0^{1,N}(\Omega)$, $R_0\geq\sup_{x\in \Omega} |x|$ and 
\begin{equation}
\lambda_N=\left(\frac{N-1}{N}\right)^N
\end{equation}
is the optimal constant. For the definition of the sequence $(X_k)_{k\geq 1}$ see Section \ref{sec:preliminaries}.
Our main result is
\begin{theorem}
\label{thm:main}
Let $N,m\in\mathbb{N},\ N,m\geq 2$, $\Omega\subset \RR^N$ be a bounded, smooth, convex domain which contains the origin and $R_0\geq \sup_{x\in \Omega} |x|$. There exists $h_0\in (0,1)$ which depends on $N,m$, the domain $\Omega$, $R_0$, $\sigma$ and $\rho$ (the mesh characteristics) such that for any $h\in (0,h_0)$ the following sharp bound holds for the difference $\lambda_{N,h}(\Omega)-\lambda_N$:
\begin{equation}
\lambda_{N,h}(\Omega)-\lambda_N\sim \sum_{j=2}^{m} X^2_2(h)\dots X^2_j(h).
\end{equation}
\end{theorem}

The main ingredients to obtain this result are the following ones. The first one is a series improvement of the critical Hardy's inequality as in \cite[Theorem B]{tertikas2003} (see Section \ref{sec:lower-bound}). This will give us the lower bound in the above theorem. The second one is a "ground state" representation as in \cite[Theorem 1.1]{ioku2015} together with a well-chosen competitor $u_\eps$ such that 
\[
\frac{\|u_\eps\|^N_{\dot{W}^{1,N}(\Omega)}}{\Big\|u_\eps |x|^{-1} \left(\log\left(\frac{eR_0}{|x|}\right)\right)^{-1}\Big\|^N_{L^N(\Omega)}}-\lambda_{N}\lesssim  \sum_{j=2}^{m} X^2_2(h)\dots X^2_j(h)
.\]
These ingredients together with the classical properties of the piecewise linear finite element space approximations will give us the main result of this manuscript.
 
The paper is organized as follows: in Section \ref{sec:preliminaries} we define the functions $(X_k)_{k\geq 1}$ and we present the discrete framework, while in Sections \ref{sec:lower-bound} and \ref{sec:upper-bound} we derive the lower and upper bounds respectively, completing the proof of the main theorem. Finally, the Appendix collects the proofs of several technical results that play an important role in deriving the optimal convergence rate from Theorem \ref{thm:main}.
\section{Preliminaries}\label{sec:preliminaries}
Let $m\in\mathbb{N}, m\geq 2$. As in \cite{tertikas2003} we consider the sequence of functions $(X_k)_{k\geq 1}$ such that $$X_k:(0,1]\rightarrow (0,1],\ k\geq 1,$$ $$X_1(t)=(1-\log t)^{-1},\ t\in (0,1]$$ and $$X_k=X_{k-1}\circ X_1=X_1\circ X_{k-1},\  k\geq 2.$$ 
Note that each $X_k$ is increasing. 

We will also consider the sequence of functions $(a_k)_{k\geq 1}$ such that $$a_k:[1,\infty)\rightarrow [1,\infty),\ k\geq 1,$$ $$a_1(t)=t,\ t\in [1,\infty)$$ and $$ a_k(t)=a_{k-1}(1+\log t),\ t\in [1,\infty),\ k\geq 2.$$
With this notations, we can prove the following result, which will be used in the proof of Lemma \ref{lem:estimates-for-uh} and also in the proof of the lower bound of Theorem \ref{thm:main}:
\begin{lemma}
\label{lem:the-sequence-Xk}
Let $A\geq 1$ and $\tau_1,\tau_2\in (0,1]$ be such that $X_1(\tau_1)\geq \frac{X_1(\tau_2)}{A}$. Then $$X_k(\tau_1)\geq \frac{X_k(\tau_2)}{a_k(A)},\ \text{for any } k\geq 2.$$ Moreover, for $\lambda,\tau\in (0,1],$ $$X_1(\lambda\tau)\geq \frac{X_1(\tau)}{1-\log\lambda},\ \text{hence } X_k(\lambda\tau)\geq \frac{X_k(\tau)}{a_k(1-\log\lambda)},\ \text{for any } k\geq 2.$$
\end{lemma}
\begin{proof}
The second claim follows from the fact that $$1-\log(\lambda\tau)\leq (1-\log\lambda)(1-\log\tau).$$ We will prove the first claim by induction on $k$, and $k=1$ is the hypothesis. For $k\geq 2$, since $X_{k-1}$ is increasing, we get that $$X_k(\tau_1)=X_{k-1}(X_1(\tau_1))\geq X_{k-1}\left(\frac{X_1(\tau_2)}{A}\right).$$ By the second claim, $$X_1\left(\frac{X_1(\tau_2)}{A}\right)\geq \frac{X_1(X_1(\tau_2))}{1+\log A}.$$ Using the induction hypothesis we get that $$X_{k-1}\left(\frac{X_1(\tau_2)}{A}\right)\geq \frac{X_{k-1}(X_1(\tau_2))}{a_{k-1}(1+\log A)}=\frac{X_k(\tau_2)}{a_k(A)}.$$
The induction claim is now proved. \end{proof}
\subsection{The discrete framework}\label{sec:discrete-framework}
Let $\omega$ be a polyhedral domain in $\RR^N$. For each small enough positive parameter $h$, we construct a partition $\TT_h$ of the domain $\omega$ into a finite set of $N-$simplices $T$ satisfying the following properties (\cite[Chapter 2]{ciarlet2002}):
\begin{enumerate}
    \item $\cup_{T\in\TT_h} T=\overline{\omega};$\\
    \item Each $T\in \TT_h$ is closed and its interior is non-empty;\\
    \item For distinct $T$ and $T'$, their interiors are disjoint;\\
    \item If $T,T'\in \TT_h$, $T\neq T'$, then either $T\cap T'=\emptyset$ or $T\cap T'$ is a common $n-$face, $n\in \{0,\dots,N-1\}$.
\end{enumerate}
For each $T\in  \TT_h$ we denote by $\rho_T$ and $h_T$ the diameter of the largest ball contained in $T$, respectively the diameter of $T$. We denote $$h\coloneqq \max_{T\in \TT_h} h_T.$$ We will consider a set of regular and quasi-uniform meshes $(\TT_h)_{h>0}$ i.e. there exists a positive constant $\sigma$ (independent of $h$) such that $$\frac{h_T}{\rho_T}\leq \sigma$$ for any $T\in\mathcal{T}_h$ and for any $h>0$, respectively $$\inf_{h>0} \frac{\min_{T\in \mathcal{T}_h} h_T}{\max_{T\in\mathcal{T}_h} h_T} \coloneqq \rho>0.$$
Each simplex $T$ of the mesh $\TT_h$ is the image of a reference simplex $\widehat{T}$ (triangle when $N=2$, tetrahedron when $N=3$ etc.) through an affine mapping $$F_T:\RR^N\rightarrow \RR^N,\ F_T(\hat{x})=B_T \hat{x}+b_T,$$ where $B_T$ is an invertible $N\times N$ matrix and $b_T\in \RR^N$ i.e. $$F_T(\widehat{T})=T,\ \forall\ T\in \TT_h.$$ The matrix $B_T$ satisfies: 
\begin{equation}
\label{eq:norm-BT}
\|B_T\|\leq \frac{h_T}{\rho_{\widehat{T}}},\ \|B_T^{-1}\|\leq \frac{h_{\widehat{T}}}{\rho_T}
\end{equation} 
and
\begin{equation}
\label{eq:det-BT}
|\det B_T|=\frac{|T|}{|\widehat{T}|}.
\end{equation}
For a fixed partition $\TT_h$, we define the finite element space 
\[V_h\coloneqq\left\{f\in C(\bar{\omega}): f\circ F_T\in \mathbb{P}^1(\widehat{T}),\ \forall\ T\in \TT_h,\  f\vert_{\partial\omega}\equiv 0\right\},\]
where $\mathbb{P}^1(\widehat{T})$ is the space of linear polynomials on $\widehat{T}$.

Let $\Omega\subset\RR^N$ be a bounded, smooth and convex domain which contains the origin. We approximate it with polyhedral domains $(\Omega_h)_{h>0}$, where $\Omega_h\subset \Omega$ for any $h$. In the sequel, $\TT_h$ is a triangulation of $\Omega_h$ and $V_h$ is the corresponding finite element space. We assume that $0\in\Omega_h$ and all boundary vertices of the mesh $\TT_h$ lie on $\partial\Omega$. Extending the functions in $V_h$ by zero outside $\Omega_h$, the finite element space $V_h$ can be viewed as a subspace of $H^1_0(\Omega)$.

We define the discrete critical Hardy constant as:
\begin{equation}
\label{eq:DiscreteCriticalHardyConstant}
\lambda_{N,h}(\Omega)\coloneqq \inf_{u_h \in V_h\setminus \{0\}}\frac{\int_{\Omega} |Du_h(x)|^N \, \dd x}{\int_{\Omega} \frac{|u_h(x)|^N}{|x|^N}X_1^N\left(\frac{|x|}{R_0}\right) \, \dd x},
\end{equation}
where $R_0\geq \sup_{x\in\Omega} |x|$ is fixed.

Note that, since the  quantity in the right hand-side of the above definition is homogeneous of degree 0 and the unit sphere in the finite-dimensional space $V_h$ induced by the weighted $L^N(\Omega)$-norm is compact, the above infimum is in fact a minimum.

We introduce the following notation: for two expressions $E$ and $F$, we write $E\lesssim F$ if there exists a constant $C>0$ which depends only on the dimension $N$, the series parameter $m$ and the constants $\sigma$ and $\rho$ such that $E\leq C\, F$. We also write $E\sim F$ provided that both $E\lesssim F$ and $F\lesssim E$ hold true. 

We also denote by $B_r(0)$ the open ball of radius $r>0$ in $\RR^N$ centered at the origin and by $\BB$ the unit ball in $\RR^N$ centered at the origin.

\section{The Lower Bound}
\label{sec:lower-bound}
The following result will play a fundamental role in deriving the lower bound in Theorem \ref{thm:main} (\cite[Theorem B]{tertikas2003}):
\begin{proposition}
\label{prop:improvement}
Let $\Omega\subset \RR^N$ be a bounded domain containing the origin and $m\in \mathbb{N}, m\geq 2$. The following improvement holds for the critical Hardy inequality:
\begin{equation}
\int_{\Omega} |Du(x)|^N \, \dd x\geq \lambda_N \int_{\Omega} \frac{|u(x)|^N}{|x|^N} X^N_1\left(\frac{|x|}{R_0}\right) \, \dd x+C_N\sum_{j=2}^{m}\int_{\Omega} \frac{|u(x)|^N}{|x|^N}X^N_1\left(\frac{|x|}{R_0}\right) X^2_2\left(\frac{|x|}{R_0}\right)\dots X^2_j\left(\frac{|x|}{R_0}\right) \, \dd x,
\end{equation}
where $u\in W_0^{1,N}(\Omega)$, $R_0\geq\sup_{x\in \Omega} |x|$ and $C_N=\frac{1}{2}\left(\frac{N-1}{N}\right)^{N-1}$.
\end{proposition}
\begin{proof}(of the lower bound in Theorem \ref{thm:main})
We consider $u_h\in V_h\setminus\{0\}$ to be a minimizer for $\lambda_{N,h}(\Omega)$ with $\int_{\Omega} \frac{|u_h(x)|^N}{|x|^N}X^N_1\left(\frac{|x|}{R_0}\right) \, \dd x=1$. Using Proposition \ref{prop:improvement} we get:
\begin{equation}
\label{eq:difference}
\begin{aligned}
\lambda_{N,h}(\Omega)-\lambda_{N}&=\int_{\Omega} |Du_h(x)|^N \, \dd x-\lambda_{N}\\
&\geq C_N\sum_{j=2}^{m} \int_{\Omega} \frac{|u_h(x)|^N}{|x|^N}X^N_1\left(\frac{|x|}{R_0}\right) X^2_2\left(\frac{|x|}{R_0}\right)\dots X^2_j\left(\frac{|x|}{R_0}\right) \, \dd x.
\end{aligned}
\end{equation}
Next, for $2\leq j\leq m$, using the fact that each $X_k$ is increasing, we get
\begin{equation}
\label{eq:2integral}
\begin{aligned}
2\int_{\Omega} & \frac{|u_h(x)|^N}{|x|^N}X^N_1\left(\frac{|x|}{R_0}\right)X^2_2\left(\frac{|x|}{R_0}\right)\dots X^2_j\left(\frac{|x|}{R_0}\right) \, \dd x\\
& \geq \int_{\Omega\setminus B_h(0)} \frac{|u_h(x)|^N}{|x|^N} X^N_1\left(\frac{|x|}{R_0}\right) X^2_2\left(\frac{|x|}{R_0}\right)\dots X^2_j\left(\frac{|x|}{R_0}\right) \, \dd x\\
&+\int_{B_{2h}(0)} \frac{|u_h(x)|^N}{|x|^N} X^N_1\left(\frac{|x|}{R_0}\right) X^2_2\left(\frac{|x|}{R_0}\right)\dots X^2_j\left(\frac{|x|}{R_0}\right) \, \dd x\\
&\geq X^2_2\left(\frac{h}{R_0}\right)\dots X^2_j\left(\frac{h}{R_0}\right) \int_{\Omega\setminus B_h(0)} \frac{|u_h(x)|^N}{|x|^N} X^N_1\left(\frac{|x|}{R_0}\right) \, \dd x\\
&+\int_{B_{2h}(0)} \frac{|u_h(x)|^N}{|x|^N} X^N_1\left(\frac{|x|}{R_0}\right) X^2_2\left(\frac{|x|}{R_0}\right)\dots X^2_j\left(\frac{|x|}{R_0}\right) \, \dd x
\end{aligned}
\end{equation}
Using Lemma \ref{lem:estimates-for-uh} and the fact that $\int_{\Omega} \frac{|u_h(x)|^N}{|x|^N} X^N_1\left(\frac{|x|}{R_0}\right) \, \dd x=1$, we further get
\begin{equation}
\int_{\Omega} \frac{|u_h(x)|^N}{|x|^N}X^N_1\left(\frac{|x|}{R_0}\right)X^2_2\left(\frac{|x|}{R_0}\right)\dots X^2_j\left(\frac{|x|}{R_0}\right) \, \dd x \gtrsim X^2_2\left(\frac{h}{R_0}\right)\dots X^2_j\left(\frac{h}{R_0}\right),
\end{equation}
for any $2\leq j\leq m$.

The lower bound in Theorem \ref{thm:main} is obtained after observing that, since $X_1(h^2)\geq \frac{X_1(h)}{2}$, we get using Lemma \ref{lem:the-sequence-Xk}, $X_j\left(\frac{h}{R_0}\right)\geq X_j(h^2)\geq \frac{X_j(h)}{a_j(2)}$, for any $2\leq j\leq m$ and any $h<<1$.
\end{proof}
\section{The Upper Bound}
\label{sec:upper-bound}

Let $\delta>0$ be such that $B_\delta(0)\subset\Omega$. In this paragraph we write $\lambda_{N,h}(\Omega;R_0)$ in place of $\lambda_{N,h}(\Omega)$ in order to indicate the dependence on the parameter $R_0.$ The quotient in \eqref{eq:DiscreteCriticalHardyConstant} is invariant under dilations, so $$\lambda_{N,h}(\Omega;R_0)=\lambda_{N,h/\delta}(\delta^{-1}\Omega;R_0/\delta),$$
where $\delta^{-1}\Omega$ is endowed with the dilated mesh, which has the same constants $\sigma$ and $\rho$. Moreover, if $h\le\min\{1,\delta^2\}$, then $h/\delta\le h^{1/2}$, so that $X_1(h)\ge\frac12X_1(h^{1/2})\ge\frac12X_1(h/\delta)$ and, by Lemma \ref{lem:the-sequence-Xk}, $X_j(h)\ge X_j(h/\delta)/a_j(2)$ for any $j\ge2$. Hence an upper bound in terms of $h/\delta$ implies the same bound in terms of $h$, up to a constant which depends only on $m$. Therefore, we may assume that $\delta=1$, i.e. $\mathcal B\subset\Omega$, so that $R_0\ge1$.

\vspace{0.5cm}

 We will consider an approximating sequence $u_\eps$ of $$\tilde{u}_1(x)\coloneqq\left(\log\left(\frac{eR_0}{|x|}\right)\right)^{\frac{N-1}{N}} \left(\log\left(\log\left(\frac{eR_0}{|x|}\right)\right)\right)^{\alpha},\ \alpha\geq 1.$$ 

\vspace{0.5cm}

In what follows, $\alpha$ and the functions $\xi$ and $\psi$ introduced below are fixed, and $\varepsilon$ is small enough, depending on $N,\alpha,R_0$. The bounds in the regions $|x|>\frac14$ (in this section) and $|x|>C_0$ (in Lemma \ref{lem:D2u-norm-bound}) hold with constants which may also depend on $R_0$, but not on $\varepsilon$. The corresponding terms are therefore absorbed by the terms which tend to infinity as $\varepsilon\to 0$, so that the final estimates in Proposition \ref{prop:estimate-on-Hardy-deficit} and Lemma \ref{lem:D2u-norm-bound} hold, for $\varepsilon\le\varepsilon_0(N,\alpha,R_0)$, with constants which do not depend on $R_0$.

\vspace{0.5cm}

Let $L_\eps=\log\left(\frac{eR_0}{\eps}\right)$ and $r_\eps=eR_0 e^{-(L_\eps)^2}\in (0,\eps)$, so that $\log\left(\frac{eR_0}{r_\eps}\right)=(L_\eps)^2$. We introduce the functions $$f,g:[r_\eps,\eps]\rightarrow \RR,\ g(r)\coloneqq\log\left(\frac{(L_\eps)^2}{\log\left(\frac{eR_0}{r}\right)}\right) \text{and } f(r)\coloneqq \frac{g(r)}{\log(L_\eps)}.$$ They satisfy the following properties:
\begin{enumerate}
\item $g$ is strictly increasing, with $g(r_\eps)=0$ and $g(\eps)=\log(L_\eps)$; these imply that $f$ is strictly increasing, with $f(r_\eps)=0$ and $f(\eps)=1$;\\
\item $g'(r)=\frac{1}{r\log\left(\frac{eR_0}{r}\right)}$ and $g''(r)=-\frac{1}{r^2\left(\log\left(\frac{eR_0}{r}\right)\right)^2}\left[\log\left(\frac{eR_0}{r}\right)-1\right]$; these imply that $|f'(r)|\leq \frac{1}{r\log\left(\frac{eR_0}{r}\right) \log(L_\eps)}$ and $|f''(r)|\leq \frac{1}{r^2\log\left(\frac{eR_0}{r}\right) \log(L_\eps)}$.
\end{enumerate} 

Let us consider now the function $$\eta_\eps : \RR^N\rightarrow \RR,\ \eta_\eps(x)=
\begin{cases}
0, & \text{if } |x|\leq r_\eps\\
\xi(f(|x|)), & \text{if } |x|\in (r_\eps,\eps)\\
1, & \text{if } |x|\geq \eps,
\end{cases}$$ 
where $\xi:[0,1]\rightarrow [0,1]$ is a smooth function such that for some constant $\mu\in \left(0,\frac{1}{2}\right)$, $\xi=0$ on $[0,\mu]$ and $\xi=1$ on $[1-\mu,1]$. It satisfies the following properties:
\begin{enumerate}
\item $|\eta'_\eps(r)|\lesssim \frac{1}{r\log\left(\frac{eR_0}{r}\right) \log|\log \eps|}$ if $r\in (r_\eps,\eps)$ and vanishes otherwise, which implies that $|D\eta_\eps(x)|\lesssim \frac{1}{|x|\log\left(\frac{eR_0}{|x|}\right) \log|\log \eps|}$ for $|x|\in (r_\eps,\eps)$ and vanishes otherwise;\\
\item $|\eta''_\eps(r)|\lesssim \frac{1}{r^2 \log\left(\frac{eR_0}{r}\right) \log|\log \eps|}$ if $r\in (r_\eps,\eps)$ and vanishes otherwise, which implies that $|D^2\eta_\eps(x)|\lesssim \frac{1}{|x|^2\log\left(\frac{eR_0}{|x|}\right)\log|\log\eps|}$ for $|x|\in (r_\eps,\eps)$ and vanishes otherwise.
\end{enumerate}

With this, we form the function $$u_\eps(x)=\tilde{u}_1(x) \eta_\eps(x) \psi(|x|)\in C^\infty_c(\Omega),$$ where $\psi\in C^\infty_c(\RR)$ is such that $\psi(r)=1$ for $|r|\leq \frac{1}{4}$ and $\psi(r)=0$ for $|r|\geq \frac{1}{2}$. 

\vspace{0.5cm}

For $h<\frac12$ we have $\operatorname{supp}u_\varepsilon\subset\overline B_{1/2}(0) \subset\Omega_h$. Indeed, any point of $\partial\Omega_h$ belongs to a face of diameter at most $h$ with vertices on $\partial\Omega$, so its distance to $\partial\Omega$ is at most $h$, while the distance from any point of $\overline B_{1/2}(0)$ to $\partial\Omega$ is at least $\frac12$. Hence $\overline B_{1/2}(0)$, which is connected and contains $0\in\Omega_h$, does not meet $\partial\Omega_h$, so it is included in $\Omega_h$.

\vspace{0.5cm}

The following proposition provides an upper bound for the critical Hardy deficit:
\begin{proposition}
\label{prop:estimate-on-Hardy-deficit}
If we denote $$A_\eps\coloneqq \int_{\Omega} |Du_\eps(x)|^N \, \dd x-\lambda_N \int_{\Omega} \frac{|u_\eps(x)|^N}{|x|^N \left(\log\left(\frac{eR_0}{|x|}\right)\right)^N} \, \dd x$$
and $$B_\eps\coloneqq \int_{\Omega} \frac{|u_\eps(x)|^N}{|x|^N \left(\log\left(\frac{eR_0}{|x|}\right)\right)^N} \, \dd x,$$ then $$A_\eps\lesssim \left(\log|\log\eps|\right)^{N\alpha-1}$$ and $$B_\eps\sim \left(\log|\log\eps|\right)^{N\alpha+1}.$$
\end{proposition}
\begin{remark} We obtain that $\frac{A_\eps}{B_\eps}\lesssim \frac{1}{\left(\log|\log\eps|\right)^2}$.
\end{remark}
\begin{proof}
Since $\eta_\eps(x)=1$ for $|x|\geq \eps$ and $\psi(|x|)=1$ for $|x|\leq \frac{1}{4}$, we get that
\begin{equation*}
\begin{aligned}
B_\eps&\geq \int_{\overline{B}_{\frac{1}{4}}(0)\setminus B_\eps(0)} \frac{\left(\log\left(\frac{eR_0}{|x|}\right)\right)^{N-1} \left(\log\left(\log\left(\frac{eR_0}{|x|}\right)\right)\right)^{N\alpha}} {|x|^N \left(\log\left(\frac{eR_0}{|x|}\right)\right)^N} \, \dd x\\
&\gtrsim \int_{\eps}^{\frac{1}{4}} \frac{\left(\log\left(\log\left(\frac{eR_0}{r}\right)\right)\right)^{N\alpha}}{r\log\left(\frac{eR_0}{r}\right)} \, \dd r\\
&\gtrsim \left(\log|\log\eps|\right)^{N\alpha+1}.
\end{aligned}
\end{equation*}
Since $\eta_\eps(x)=0$ for $|x|\leq r_\eps$, $|\eta_\eps(x)|\leq 1$ for any $x\in \RR^N$, $\psi(|x|)=0$ for $|x|\geq \frac{1}{2}$ and $|\psi(|x|)|\leq 1$ for any $x\in\RR^N$, we also get the upper bound:
\begin{equation*}
\begin{aligned}
B_\eps&\leq \int_{B_{\frac{1}{2}}(0)\setminus \overline{B}_{r_\eps}(0)} \frac{\left(\log\left(\frac{eR_0}{|x|}\right)\right)^{N-1} \left(\log\left(\log\left(\frac{eR_0}{|x|}\right)\right)\right)^{N\alpha}} {|x|^N \left(\log\left(\frac{eR_0}{|x|}\right)\right)^N} \, \dd x\\
&\lesssim \left(\log|\log\eps|\right)^{N\alpha+1}.
\end{aligned}
\end{equation*}
Turning to $A_\eps$, since the function $u_\eps$ is radial, we can employ \cite[Theorem 1.1]{ioku2015} to get:
\begin{equation}
\label{eq:representation-for-Aeps}
A_\eps=N\lambda_N\int_{\RR^N} R_N\left(\frac{u_\eps(x)}{|x|\log\left(\frac{eR_0}{|x|}\right)},-\frac{N}{N-1} \frac{x}{|x|}Du_\eps(x)\right) \left|\frac{N}{N-1} \frac{x}{|x|}Du_\eps(x)+\frac{u_\eps(x)}{|x|\log\left(\frac{eR_0}{|x|}\right)}\right|^2 \, \dd x,
\end{equation} 
where, for $a,b\in\RR$, $$R_N(a,b)=
\begin{cases}
\frac{\frac{1}{N} |b|^N+\frac{N-1}{N} |a|^N-|a|^{N-2}ab}{|a-b|^2}, & \text{if } a\neq b\\
\frac{N-1}{2} |a|^{N-2}, & \text{if } a=b.
\end{cases}
$$
It is known that \cite[Proposition 1.1]{ioku2015}
\begin{equation*}
0\leq R_N(a,b)\leq \frac{N-1}{2} \left(\max\left\{|a|,|b|\right\}\right)^{N-2},\ \text{for any } a,b\in\RR
\end{equation*}
and 
\begin{equation*}
R_2(a,b)=\frac{1}{2},\ \text{for any } a,b\in\RR.
\end{equation*}

We split the integral in \eqref{eq:representation-for-Aeps} in five pieces and we treat them separately.\\
  
\textbf{Case I.} $|x|\leq r_\eps$\\

Since $\eta_\eps(x)=0$ and $|D\eta_\eps(x)|=0$, we get that $u_\eps(x)=0$ and $|Du_\eps(x)|=0$. These imply that 
\begin{equation}
\label{eq:case1}
\int_{\overline{B}_{r_\eps}(0)} R_N\left(\frac{u_\eps(x)}{|x|\log\left(\frac{eR_0}{|x|}\right)},-\frac{N}{N-1} \frac{x}{|x|}Du_\eps(x)\right) \left|\frac{N}{N-1} \frac{x}{|x|}Du_\eps(x)+\frac{u_\eps(x)}{|x|\log\left(\frac{eR_0}{|x|}\right)}\right|^2 \, \dd x=0.
\end{equation}

\textbf{Case II.} $|x|\geq \frac{1}{2}$\\

Since $\psi(|x|)=0$ and $|D\psi(|x|)|=0$, we obtain: $u_\eps(x)=0$ and $|Du_\eps(x)|=0$. These imply that 
\begin{equation}
\label{eq:case2}
\int_{\RR^N\setminus B_{\frac{1}{2}}(0)} R_N\left(\frac{u_\eps(x)}{|x|\log\left(\frac{eR_0}{|x|}\right)},-\frac{N}{N-1} \frac{x}{|x|}Du_\eps(x)\right) \left|\frac{N}{N-1} \frac{x}{|x|}Du_\eps(x)+\frac{u_\eps(x)}{|x|\log\left(\frac{eR_0}{|x|}\right)}\right|^2 \, \dd x=0.
\end{equation}

\textbf{Case III.} $|x|\in \left(\frac{1}{4},\frac{1}{2}\right)$\\

In this case, $\eta_\eps(x)=1$, $|D\eta_\eps(x)|=0$, so that $u_\eps(x)=\tilde{u}_1(x) \psi(|x|)$ and $|u_\eps(x)|, |Du_\eps(x)|\lesssim 1$. Thus, 
\begin{equation*}
\begin{aligned}
R_N&\left(\frac{u_\eps(x)}{|x|\log\left(\frac{eR_0}{|x|}\right)},-\frac{N}{N-1} \frac{x}{|x|}Du_\eps(x)\right) \left|\frac{N}{N-1} \frac{x}{|x|}Du_\eps(x)+\frac{u_\eps(x)}{|x|\log\left(\frac{eR_0}{|x|}\right)}\right|^2\\
&\leq \frac{1}{N} \left|\frac{N}{N-1} \frac{x}{|x|}Du_\eps(x)\right|^N+\frac{N-1}{N}\left|\frac{u_\eps(x)}{|x|\log\left(\frac{eR_0}{|x|}\right)}\right|^N\\
&+\left|\frac{u_\eps(x)}{|x|\log\left(\frac{eR_0}{|x|}\right)}\right|^{N-2}\frac{u_\eps(x)}{|x|\log\left(\frac{eR_0}{|x|}\right)}\frac{N}{N-1} \frac{x}{|x|}Du_\eps(x)\\
&\lesssim 1.
\end{aligned}
\end{equation*}
Consequently,
\begin{equation}
\label{eq:case3}
\int_{B_{\frac{1}{2}}(0)\setminus \overline{B}_{\frac{1}{4}}(0)} R_N\left(\frac{u_\eps(x)}{|x|\log\left(\frac{eR_0}{|x|}\right)},-\frac{N}{N-1} \frac{x}{|x|}Du_\eps(x)\right) \left|\frac{N}{N-1} \frac{x}{|x|}Du_\eps(x)+\frac{u_\eps(x)}{|x|\log\left(\frac{eR_0}{|x|}\right)}\right|^2 \, \dd x\lesssim 1.
\end{equation}

\textbf{Case IV.} $|x|\in \left[\eps,\frac{1}{4}\right]$\\

In this case, $\psi(|x|)=\eta_\eps(x)=1$ so that $u_\eps(x)=\tilde{u}_1(x)=\left(\log\left(\frac{eR_0}{|x|}\right)\right)^{\frac{N-1}{N}}\left(\log\left(\log\left(\frac{eR_0}{|x|}\right)\right)\right)^{\alpha}$. Thus, $$\frac{u_\eps(x)}{|x|\log\left(\frac{eR_0}{|x|}\right)}=\frac{1}{|x|} \left(\log\left(\frac{eR_0}{|x|}\right)\right)^{-\frac{1}{N}}\left(\log\left(\log\left(\frac{eR_0}{|x|}\right)\right)\right)^{\alpha}$$ and $$-\frac{x}{|x|}Du_\eps(x)=\frac{1}{|x|} \left(\log\left(\frac{eR_0}{|x|}\right)\right)^{-\frac{1}{N}}\left(\log\left(\log\left(\frac{eR_0}{|x|}\right)\right)\right)^{\alpha-1}\left[\frac{N-1}{N}\log\left(\log\left(\frac{eR_0}{|x|}\right)\right)+\alpha\right].$$
Therefore,
\begin{equation*}
\begin{aligned}
R_N&\left(\frac{u_\eps(x)}{|x|\log\left(\frac{eR_0}{|x|}\right)},-\frac{N}{N-1} \frac{x}{|x|}Du_\eps(x)\right) \left|\frac{N}{N-1} \frac{x}{|x|}Du_\eps(x)+\frac{u_\eps(x)}{|x|\log\left(\frac{eR_0}{|x|}\right)}\right|^2\\
&\leq \frac{1}{N}\left(\frac{N}{N-1}\right)^N \frac{1}{|x|^N}\left(\log\left(\frac{eR_0}{|x|}\right)\right)^{-1}\left(\log\left(\log\left(\frac{eR_0}{|x|}\right)\right)\right)^{N\alpha-N}\left[\frac{N-1}{N}\log\left(\log\left(\frac{eR_0}{|x|}\right)\right)+\alpha\right]^N\\
&+\frac{N-1}{N}\frac{1}{|x|^N}\left(\log\left(\frac{eR_0}{|x|}\right)\right)^{-1} \left(\log\left(\log\left(\frac{eR_0}{|x|}\right)\right)\right)^{N\alpha}\\
&-\frac{N}{N-1}\frac{1}{|x|^N}\left(\log\left(\frac{eR_0}{|x|}\right)\right)^{-1} \left(\log\left(\log\left(\frac{eR_0}{|x|}\right)\right)\right)^{N\alpha-1}\left[\frac{N-1}{N}\log\left(\log\left(\frac{eR_0}{|x|}\right)\right)+\alpha\right]\\
&=\frac{1}{|x|^N}  \left(\log\left(\frac{eR_0}{|x|}\right)\right)^{-1} \left(\log\left(\log\left(\frac{eR_0}{|x|}\right)\right)\right)^{N\alpha-N}\times\\
&\Big\{\frac{1}{N}\left(\frac{N}{N-1}\right)^N \left[\frac{N-1}{N}\log\left(\log\left(\frac{eR_0}{|x|}\right)\right)+\alpha\right]^N+\frac{N-1}{N} \left(\log\left(\log\left(\frac{eR_0}{|x|}\right)\right)\right)^N\\
&-\left(\log\left(\log\left(\frac{eR_0}{|x|}\right)\right)\right)^N-\frac{N\alpha}{N-1}\left(\log\left(\log\left(\frac{eR_0}{|x|}\right)\right)\right)^{N-1}\Big\}\\
&=\frac{1}{|x|^N}  \left(\log\left(\frac{eR_0}{|x|}\right)\right)^{-1} \left(\log\left(\log\left(\frac{eR_0}{|x|}\right)\right)\right)^{N\alpha-N}\frac{1}{N} \sum_{k=2}^{N} \binom{N}{k}\left(\log\left(\log\left(\frac{eR_0}{|x|}\right)\right)\right)^{N-k} \left(\frac{N\alpha}{N-1}\right)^k\\
&\lesssim \frac{1}{|x|^N} \left(\log\left(\frac{eR_0}{|x|}\right)\right)^{-1} \left(\log|\log\eps|\right)^{N\alpha-2}.\\
\end{aligned}
\end{equation*}
Consequently,
\begin{equation}
\label{eq:case4}
\begin{aligned}
&\int_{\overline{B}_{\frac{1}{4}}(0)\setminus B_{\eps}(0)} R_N\left(\frac{u_\eps(x)}{|x|\log\left(\frac{eR_0}{|x|}\right)},-\frac{N}{N-1} \frac{x}{|x|}Du_\eps(x)\right) \left|\frac{N}{N-1} \frac{x}{|x|}Du_\eps(x)+\frac{u_\eps(x)}{|x|\log\left(\frac{eR_0}{|x|}\right)}\right|^2 \, \dd x\\
&\lesssim \left(\log|\log\eps|\right)^{N\alpha-2} \int_{\eps}^{\frac{1}{4}} \frac{1}{r\log\left(\frac{eR_0}{r}\right)} \, \dd r\\
&\lesssim \left(\log|\log\eps|\right)^{N\alpha-1}.
\end{aligned}
\end{equation}

\textbf{Case V.} $|x|\in (r_\eps,\eps)$\\

In this case, $\psi(|x|)=1$ and $|D\psi(|x|)|=0$ so that $$u_\eps(x)=\tilde{u}_1(x) \eta_\eps(x)=\left(\log\left(\frac{eR_0}{|x|}\right)\right)^{\frac{N-1}{N}}\left(\log\left(\log\left(\frac{eR_0}{|x|}\right)\right)\right)^{\alpha}\eta_\eps(x).$$ Thus, 
\begin{equation*}
\begin{aligned}
-\frac{x}{|x|}Du_\eps(x)&=\frac{1}{|x|} \left(\log\left(\frac{eR_0}{|x|}\right)\right)^{-\frac{1}{N}} \left(\log\left(\log\left(\frac{eR_0}{|x|}\right)\right)\right)^{\alpha-1}\left[\frac{N-1}{N}\log\left(\log\left(\frac{eR_0}{|x|}\right)\right)+\alpha\right]\eta_\eps(x)\\
&-\frac{x D\eta_\eps(x)}{|x|}  \left(\log\left(\frac{eR_0}{|x|}\right)\right)^{\frac{N-1}{N}} \left(\log\left(\log\left(\frac{eR_0}{|x|}\right)\right)\right)^{\alpha}. 
\end{aligned}
\end{equation*}
Therefore,
\begin{equation}
\label{eq:bound-on-R-N}
\begin{aligned}
R_N&\left(\frac{u_\eps(x)}{|x|\log\left(\frac{eR_0}{|x|}\right)},-\frac{N}{N-1} \frac{x}{|x|}Du_\eps(x)\right) \left|\frac{N}{N-1} \frac{x}{|x|}Du_\eps(x)+\frac{u_\eps(x)}{|x|\log\left(\frac{eR_0}{|x|}\right)}\right|^2\\
&\leq \frac{1}{N} \left|\frac{N}{N-1}\frac{x}{|x|} Du_\eps(x)\right|^N+\frac{N-1}{N}\frac{u^N_\eps(x)}{|x|^N\left(\log\left(\frac{eR_0}{|x|}\right)\right)^N}+\frac{N}{N-1}\frac{u^{N-1}_\eps(x)}{|x|^N\left(\log\left(\frac{eR_0}{|x|}\right)\right)^{N-1}} x Du_\eps(x)\\
&\leq \frac{1}{N} \Big|\frac{N}{N-1}\frac{1}{|x|}\left(\log\left(\frac{eR_0}{|x|}\right)\right)^{\frac{N-1}{N}}\left(\log\left(\log\left(\frac{eR_0}{|x|}\right)\right)\right)^{\alpha}D\eta_\eps(x)x\\
&-\frac{1}{|x|}\left(\log\left(\frac{eR_0}{|x|}\right)\right)^{-\frac{1}{N}}\left(\log\left(\log\left(\frac{eR_0}{|x|}\right)\right)\right)^{\alpha}\eta_\eps(x)\\
&-\frac{N\alpha}{N-1}\frac{1}{|x|}\left(\log\left(\frac{eR_0}{|x|}\right)\right)^{-\frac{1}{N}}\left(\log\left(\log\left(\frac{eR_0}{|x|}\right)\right)\right)^{\alpha-1}\eta_\eps(x)\Big|^N\\
&+\frac{N-1}{N}\frac{1}{|x|^N}\left(\log\left(\frac{eR_0}{|x|}\right)\right)^{-1}\left(\log\left(\log\left(\frac{eR_0}{|x|}\right)\right)\right)^{N\alpha}\eta^N_\eps(x)\\
&+\frac{N}{N-1}\frac{1}{|x|^N} \left(\log\left(\log\left(\frac{eR_0}{|x|}\right)\right)\right)^{N\alpha}\eta^{N-1}_\eps(x)D\eta_\eps(x)x\\
&-\frac{1}{|x|^N}\left(\log\left(\frac{eR_0}{|x|}\right)\right)^{-1}\left(\log\left(\log\left(\frac{eR_0}{|x|}\right)\right)\right)^{N\alpha}\eta^N_\eps(x)\\
&-\frac{N\alpha}{N-1}\frac{1}{|x|^N} \left(\log\left(\frac{eR_0}{|x|}\right)\right)^{-1}\left(\log\left(\log\left(\frac{eR_0}{|x|}\right)\right)\right)^{N\alpha-1}\eta^N_\eps(x)\\
&=\frac{1}{|x|^N} \left(\log\left(\frac{eR_0}{|x|}\right)\right)^{-1}\left(\log\left(\log\left(\frac{eR_0}{|x|}\right)\right)\right)^{N\alpha-N}\times\\
&\Big\{\frac{1}{N}\left|\frac{N}{N-1}\log\left(\frac{eR_0}{|x|}\right)\log\left(\log\left(\frac{eR_0}{|x|}\right)\right)D\eta_\eps(x)x-\eta_\eps(x)\left[\log\left(\log\left(\frac{eR_0}{|x|}\right)\right)+\frac{N\alpha}{N-1}\right]\right|^N\\
&-\frac{1}{N}\left(\log\left(\log\left(\frac{eR_0}{|x|}\right)\right)\right)^N\eta^N_\eps(x)+\frac{N}{N-1}\log\left(\frac{eR_0}{|x|}\right)\left(\log\left(\log\left(\frac{eR_0}{|x|}\right)\right)\right)^N\eta^{N-1}_\eps(x)D\eta_\eps(x) x\\
&-\frac{N\alpha}{N-1}\left(\log\left(\log\left(\frac{eR_0}{|x|}\right)\right)\right)^{N-1}\eta^N_\eps(x)\Big\}.
\end{aligned}
\end{equation}
\textit{Case a.} $(0\leq) \eta_\eps(x)\left[\log\left(\log\left(\frac{eR_0}{|x|}\right)\right)+\frac{N\alpha}{N-1}\right]\leq \frac{N}{N-1}\log\left(\frac{eR_0}{|x|}\right)\log\left(\log\left(\frac{eR_0}{|x|}\right)\right)D\eta_\eps(x)x$\\
Since 
\begin{equation}
\label{eq:bound-on-log-Deta}
\left|\log\left(\frac{eR_0}{|x|}\right)\log\left(\log\left(\frac{eR_0}{|x|}\right)\right)D\eta_\eps(x)x\right|\lesssim 1,
\end{equation}
we get that $\eta_\eps(x)\log\left(\log\left(\frac{eR_0}{|x|}\right)\right)\lesssim 1$. Thus,
\begin{equation}
\label{eq:case-a-rel-1}
\begin{aligned}
&\frac{1}{N}\left|\frac{N}{N-1}\log\left(\frac{eR_0}{|x|}\right)\log\left(\log\left(\frac{eR_0}{|x|}\right)\right)D\eta_\eps(x)x-\eta_\eps(x)\left[\log\left(\log\left(\frac{eR_0}{|x|}\right)\right)+\frac{N\alpha}{N-1}\right]\right|^N\\
&-\frac{1}{N}\left(\log\left(\log\left(\frac{eR_0}{|x|}\right)\right)\right)^N\eta^N_\eps(x)+\frac{N}{N-1}\log\left(\frac{eR_0}{|x|}\right)\left(\log\left(\log\left(\frac{eR_0}{|x|}\right)\right)\right)^N\eta^{N-1}_\eps(x)D\eta_\eps(x) x\\
&-\frac{N\alpha}{N-1}\left(\log\left(\log\left(\frac{eR_0}{|x|}\right)\right)\right)^{N-1}\eta^N_\eps(x)\\
&\lesssim 1.
\end{aligned}
\end{equation}
From \eqref{eq:bound-on-R-N} and \eqref{eq:case-a-rel-1}, we get that 
\begin{equation}
\label{eq:case-a-rel-2}
\begin{aligned}
R_N&\left(\frac{u_\eps(x)}{|x|\log\left(\frac{eR_0}{|x|}\right)},-\frac{N}{N-1} \frac{x}{|x|}Du_\eps(x)\right) \left|\frac{N}{N-1} \frac{x}{|x|}Du_\eps(x)+\frac{u_\eps(x)}{|x|\log\left(\frac{eR_0}{|x|}\right)}\right|^2\\
&\lesssim \frac{1}{|x|^N} \left(\log\left(\frac{eR_0}{|x|}\right)\right)^{-1}\left(\log\left(\log\left(\frac{eR_0}{|x|}\right)\right)\right)^{N\alpha-N}\lesssim \frac{1}{|x|^N} \left(\log\left(\frac{eR_0}{|x|}\right)\right)^{-1}  (\log|\log \eps|)^{N\alpha-N},
\end{aligned}
\end{equation}
where we have used that, since $|x|\in (r_\eps,\eps)$, 
\begin{equation}
\label{eq:bound-on-loglog}
\log\left(\log\left(\frac{eR_0}{|x|}\right)\right)\sim \log |\log\eps|.
\end{equation}
\textit{Case b.} $\eta_\eps(x)\left[\log\left(\log\left(\frac{eR_0}{|x|}\right)\right)+\frac{N\alpha}{N-1}\right]\geq \frac{N}{N-1}\log\left(\frac{eR_0}{|x|}\right)\log\left(\log\left(\frac{eR_0}{|x|}\right)\right)D\eta_\eps(x)x$\\

In this case we get:
\begin{equation}
\label{eq:case-b-rel-1}
\begin{aligned}
&\frac{1}{N}\left|\frac{N}{N-1}\log\left(\frac{eR_0}{|x|}\right)\log\left(\log\left(\frac{eR_0}{|x|}\right)\right)D\eta_\eps(x)x-\eta_\eps(x)\left[\log\left(\log\left(\frac{eR_0}{|x|}\right)\right)+\frac{N\alpha}{N-1}\right]\right|^N\\
&-\frac{1}{N}\left(\log\left(\log\left(\frac{eR_0}{|x|}\right)\right)\right)^N\eta^N_\eps(x)+\frac{N}{N-1}\log\left(\frac{eR_0}{|x|}\right)\left(\log\left(\log\left(\frac{eR_0}{|x|}\right)\right)\right)^N\eta^{N-1}_\eps(x)D\eta_\eps(x) x\\
&-\frac{N\alpha}{N-1}\left(\log\left(\log\left(\frac{eR_0}{|x|}\right)\right)\right)^{N-1}\eta^N_\eps(x)\\
&=\frac{1}{N} \eta^N_\eps(x) \sum_{k=2}^{N} \binom{N}{k} \left(\log\left(\log\left(\frac{eR_0}{|x|}\right)\right)\right)^{N-k} \left(\frac{N\alpha}{N-1}\right)^k\\
&-\frac{N}{N-1}\eta^{N-1}_\eps(x)\log\left(\frac{eR_0}{|x|}\right)\log\left(\log\left(\frac{eR_0}{|x|}\right)\right) D\eta_\eps(x) x\times\\
&\sum_{k=1}^{N-1} \binom{N-1}{k}\left(\log\left(\log\left(\frac{eR_0}{|x|}\right)\right)\right)^{N-1-k}\left(\frac{N\alpha}{N-1}\right)^k+\frac{1}{N}\sum_{k=2}^{N}\binom{N}{k}\times\\
& \eta^{N-k}_\eps(x) \left[\log\left(\log\left(\frac{eR_0}{|x|}\right)\right)+\frac{N\alpha}{N-1}\right]^{N-k} (-1)^k \left(\frac{N}{N-1}\right)^k \left(\log\left(\frac{eR_0}{|x|}\right)\log\left(\log\left(\frac{eR_0}{|x|}\right)\right)D\eta_\eps(x)x\right)^k\\
&\lesssim \left(\log|\log\eps|\right)^{N-2},
\end{aligned}
\end{equation}
where we have used \eqref{eq:bound-on-log-Deta} and \eqref{eq:bound-on-loglog}. From \eqref{eq:bound-on-R-N} and \eqref{eq:case-b-rel-1} we further get
\begin{equation}
\label{eq:case-b-rel-2}
\begin{aligned}
R_N&\left(\frac{u_\eps(x)}{|x|\log\left(\frac{eR_0}{|x|}\right)},-\frac{N}{N-1} \frac{x}{|x|}Du_\eps(x)\right) \left|\frac{N}{N-1} \frac{x}{|x|}Du_\eps(x)+\frac{u_\eps(x)}{|x|\log\left(\frac{eR_0}{|x|}\right)}\right|^2\\
&\lesssim \frac{1}{|x|^N} \left(\log\left(\frac{eR_0}{|x|}\right)\right)^{-1} \left(\log|\log\eps|\right)^{N\alpha-2}.
\end{aligned}
\end{equation}
Consequently, from \eqref{eq:case-a-rel-2} and \eqref{eq:case-b-rel-2}, we arrive at:
\begin{equation}
\label{eq:case5}
\begin{aligned}
&\int_{B_{\eps}(0)\setminus \overline{B}_{r_\eps}(0)} R_N\left(\frac{u_\eps(x)}{|x|\log\left(\frac{eR_0}{|x|}\right)},-\frac{N}{N-1} \frac{x}{|x|}Du_\eps(x)\right) \left|\frac{N}{N-1} \frac{x}{|x|}Du_\eps(x)+\frac{u_\eps(x)}{|x|\log\left(\frac{eR_0}{|x|}\right)}\right|^2 \, \dd x\\
&\lesssim  \left(\log|\log\eps|\right)^{N\alpha-2} \int_{r_\eps}^{\eps} \frac{1}{r\log\left(\frac{eR_0}{r}\right)} \, \dd r\\
&\lesssim \left(\log|\log\eps|\right)^{N\alpha-1}.
\end{aligned}
\end{equation}
The proof of the estimate on $A_\eps$ is completed after putting together \eqref{eq:representation-for-Aeps}, \eqref{eq:case1}, \eqref{eq:case2}, \eqref{eq:case3}, \eqref{eq:case4} and \eqref{eq:case5}.
\end{proof}

We now prove the upper bound in Theorem \ref{thm:main}. Let us denote by $$M(h)\coloneqq \sum_{j=2}^{m} X_2(h)\dots X_j(h)$$ and we consider $$\eps=eR_0 e^{-\frac{e^{\frac{1}{2M(h)}}}{2N}}.$$ We also denote by $\Pi_h u_\eps\in V_h$ the Galerkin solution of the $N$-Laplace problem,
\begin{equation*}
\int_{\Omega} |D\Pi_h u_\eps(x)|^{N-2} D\Pi_h u_\eps(x) Dv_h(x) \, \dd x=\int_{\Omega} |Du_\eps(x)|^{N-2} Du_\eps(x) Dv_h(x) \, \dd x,\ \forall\ v_h\in V_h
\end{equation*}
(see \cite{glowinski1975}). Using \cite[Lemme 6.1]{glowinski1975}, we get that
$$\int_{\Omega} |D(\Pi_h u_\eps)(x)|^N \, \dd x\leq \int_{\Omega} |Du_\eps(x)|^N \, \dd x.$$ Thus,
\begin{equation}
\label{eq:upper-bound-1}
\lambda_{N,h}(\Omega)\leq \frac{\int_{\Omega} |D(\Pi_h u_\eps)(x)|^N \, \dd x}{\int_{\Omega} \frac{|\Pi_h u_\eps(x)|^N}{|x|^N \left(\log\left(\frac{eR_0}{|x|}\right)\right)^N} \, \dd x}\leq \frac{\int_{\Omega} |Du_\eps(x)|^N \, \dd x}{\int_{\Omega} \frac{|\Pi_h u_\eps(x)|^N}{|x|^N \left(\log\left(\frac{eR_0}{|x|}\right)\right)^N} \, \dd x}.
\end{equation}  
To bound the denominator in the above inequality, we will use that, for any real numbers $a$ and $b$ and any $\beta>0$, $$|a|^N+\frac{|a-b|^N}{\beta^{N-1}}\geq \frac{|b|^N}{(1+\beta)^{N-1}}.$$ 
Let us consider a positive real number $\beta<1$ which will be chosen later. We get:
\begin{equation*}
|\Pi_h u_\eps(x)|^N\geq \frac{|u_\eps(x)|^N}{(1+\beta)^{N-1}}-\frac{|\Pi_h u_\eps(x)-u_\eps(x)|^N}{\beta^{N-1}},\ \text{for any } x\in\Omega. 
\end{equation*}
Integrating and using the critical Hardy inequality in \eqref{eq:critical-Hardy-inequality}, we get that:
\begin{equation}
\label{eq:bound-on-denominator}
\begin{aligned}
\int_{\Omega} \frac{|\Pi_h u_\eps(x)|^N}{|x|^N \left(\log\left(\frac{eR_0}{|x|}\right)\right)^N} \, \dd x&\geq \frac{1}{(1+\beta)^{N-1}} \int_{\Omega} \frac{|u_\eps(x)|^N}{|x|^N \left(\log\left(\frac{eR_0}{|x|}\right)\right)^N} \, \dd x\\
&-\frac{1}{\beta^{N-1}} \int_{\Omega} \frac{|\Pi_h u_\eps(x)-u_\eps(x)|^N}{|x|^N \left(\log\left(\frac{eR_0}{|x|}\right)\right)^N} \, \dd x\\
&\geq  \frac{1}{(1+\beta)^{N-1}} \int_{\Omega} \frac{|u_\eps(x)|^N}{|x|^N \left(\log\left(\frac{eR_0}{|x|}\right)\right)^N} \, \dd x-\frac{1}{\beta^{N-1}\lambda_N} \int_{\Omega} |D(\Pi_h u_\eps-u_\eps)(x)|^N \, \dd x.
\end{aligned}
\end{equation}
Assuming for the moment that the right-hand side of \eqref{eq:bound-on-denominator} is positive and using \eqref{eq:upper-bound-1}, we obtain:
\begin{equation}
\label{eq:upper-bound-2}
\begin{aligned}
\lambda_{N,h}(\Omega)&\leq \frac{\int_{\Omega} |D u_\eps(x)|^N \, \dd x}{\frac{1}{(1+\beta)^{N-1}}\int_{\Omega} \frac{|u_\eps(x)|^N}{|x|^N \left(\log\left(\frac{eR_0}{|x|}\right)\right)^N} \, \dd x-\frac{1}{\beta^{N-1}\lambda_N} \int_{\Omega} |D(\Pi_h u_\eps-u_\eps)(x)|^N\, \dd x}\\
&=\frac{\frac{A_\eps}{B_\eps}+\lambda_N}{1-\left(1-\frac{1}{(1+\beta)^{N-1}} +\frac{1}{\beta^{N-1}\lambda_N}\frac{\int_{\Omega} |D(\Pi_h u_\eps-u_\eps)(x)|^N \, \dd x}{B_\eps}\right)},\\
\end{aligned}
\end{equation}
where, by Proposition \ref{prop:estimate-on-Hardy-deficit}, we have $$B_\eps\sim (M(h))^{-N\alpha-1}$$ and 
\begin{equation}
\label{eq:Aeps-Beps}
\frac{A_\eps}{B_\eps}\lesssim (M(h))^{2}\lesssim \sum_{j=2}^{m} X^2_2(h)\dots X^2_j(h).
\end{equation}
Using \cite[Th\'eor\`eme 6.1]{glowinski1975} and estimate \eqref{eq:estimate-for-D2-for-ueps} we obtain:
\begin{equation*}
\int_{\Omega} |D(\Pi_h u_\eps-u_\eps)(x)|^N \, \dd x\lesssim \|u_\eps\|^N_{\dot{W}^{2,N}(\Omega)} h^{\frac{N}{N-1}}\lesssim (M(h))^{-N\alpha-1} e^{\frac{e^{\frac{1}{M(h)}}}{4N}} h^{\frac{N}{N-1}}.
\end{equation*}

We remark that Th\'eor\`eme 6.1 in \cite{glowinski1975} is stated for a polygon in $\mathbb R^2$, but its proof works in our setting, with a constant which depends only on $N$ and $\sigma$: the monotonicity inequalities of \cite[Section 5]{glowinski1975} hold in $\mathbb R^N$ (\cite[p.~50]{glowinski1975}), $W^{2,N}\subset C^0$ in dimension $N$, $\operatorname{supp}u_\varepsilon\subset\Omega_h$, and the interpolation estimate is \cite[Theorem 3.1.6]{ciarlet2002}. We have also used that $\|Du_\varepsilon\|_{L^N(\Omega)}\lesssim\|u_\varepsilon\|_{\dot W^{2,N}(\Omega)}$, by Poincar\'e's inequality in $B_{1/2}(0)$.

\vspace{0.5cm}

Thus,
\begin{equation*}
\frac{\int_{\Omega} |D(\Pi_h u_\eps-u_\eps)(x)|^N \, \dd x}{B_\eps}\lesssim e^{\frac{e^{\frac{1}{M(h)}}}{4N}} h^{\frac{N}{N-1}}.
\end{equation*}
Further,
\begin{equation*}
1-\frac{1}{(1+\beta)^{N-1}} +\frac{1}{\beta^{N-1}\lambda_N}\frac{\int_{\Omega} |D(\Pi_h u_\eps-u_\eps)(x)|^N \, \dd x}{B_\eps}\lesssim \beta+\frac{1}{\beta^{N-1}} e^{\frac{e^{\frac{1}{M(h)}}}{4N}} h^{\frac{N}{N-1}}.
\end{equation*}
Choosing $$\beta=e^{\frac{e^{\frac{1}{M(h)}}}{4N^2}} h^{\frac{1}{N-1}}$$ and using that $X_2(h)\leq M(h)\leq (m-1) X_2(h)$ we obtain:
\begin{equation}
\label{eq:upper-bound-3}
1-\frac{1}{(1+\beta)^{N-1}} +\frac{1}{\beta^{N-1}\lambda_N}\frac{\int_{\Omega} |D(\Pi_h u_\eps-u_\eps)(x)|^N \, \dd x}{B_\eps}\lesssim e^{\frac{e^{\frac{1}{M(h)}}}{4N^2}} h^{\frac{1}{N-1}}<<(M(h))^{2}<<1,
\end{equation}
so that the right-hand side in \eqref{eq:bound-on-denominator} is positive for $h$ small enough. The upper bound in Theorem \ref{thm:main} now follows from \eqref{eq:upper-bound-2}, \eqref{eq:Aeps-Beps} and \eqref{eq:upper-bound-3}, after using the fact that $\frac{1}{1-\theta}\leq 1+2\theta$ for $\theta<<1$.

\appendix
\section{Technical Lemmas}
\label{sec:technicalities}
\begin{lemma}
\label{lem:estimates-for-uh}
Let $2\leq j\leq m$. The following estimate holds for any function $u_h\in V_h$ and for any small enough $h$:
\begin{equation}
\begin{aligned}
&\int_{B_{2h}(0)} \frac{|u_h(x)|^N}{|x|^N} X^N_1\left(\frac{|x|}{R_0}\right) X^2_2\left(\frac{|x|}{R_0}\right)\dots X^2_j\left(\frac{|x|}{R_0}\right) \, \dd x\\
&\gtrsim X^2_2\left(\frac{h}{R_0}\right)\dots X^2_j\left(\frac{h}{R_0}\right) \int_{B_h(0)} \frac{|u_h(x)|^N}{|x|^N} X^N_1\left(\frac{|x|}{R_0}\right) \, \dd x.
\end{aligned}
\end{equation}
\end{lemma}
\begin{proof}
Let $$I\coloneqq \int_{B_{2h}(0)} \frac{|u_h(x)|^N}{|x|^N} X^N_1\left(\frac{|x|}{R_0}\right) X^2_2\left(\frac{|x|}{R_0}\right)\dots X^2_j\left(\frac{|x|}{R_0}\right) \, \dd x$$ and $$J\coloneqq \int_{B_h(0)} \frac{|u_h(x)|^N}{|x|^N} X^N_1\left(\frac{|x|}{R_0}\right) \, \dd x.$$
We have:
\begin{equation}
\label{eq:integral-X1}
\int_{B_h(0)} \frac{X^N_1\left(\frac{|x|}{R_0}\right)}{|x|^N} \, \dd x=\frac{|\partial \BB|}{N-1} X^{N-1}_1\left(\frac{h}{R_0}\right).
\end{equation}
and 
\begin{equation}
\label{eq:integral-of-X1}
X_1\left(\frac{|x|}{R_0}\right)\leq X_1\left(\frac{h}{R_0}\right),\ x\in B_h(0)\setminus\{0\}.
\end{equation}
Let $$\TT^1_h\coloneqq\{T\in \TT_h: T\cap B_h(0)\neq \emptyset\}.$$ Since the diameter of any mesh simplex is at most $h$, any $T\in\TT^1_h$ is included in $B_{2h}(0)$. We also denote $$M\coloneqq \max_{T\in \TT^1_h} \|u_h\|_{L^{\infty}(T)}$$ and $$G\coloneqq \max_{T\in \TT^1_h} |Du_h\rvert_T|.$$

We claim that there exists a constant $c_1\geq 2$ which depends on $\sigma$ and $\rho$ such that 
\begin{equation}
\label{eq:c1}
G\leq c_1 M h^{-1}.
\end{equation} 

Indeed, let $T\in \TT^1_h$ be fixed. Inside $T$ there is a ball of diameter $\rho_T$ (with center $x_{0,T}$). If $|Du_h\rvert_{T}|>0$, we set $$e_T\coloneqq \frac{Du_h\rvert_{T}}{|Du_h\rvert_{T}|}\in \RR^N$$ and $$x_{\pm}\coloneqq x_{0,T}\pm \frac{\rho_T}{2} e_T\in \overline{B}_{\frac{\rho_T}{2}}(x_{0,T})\subset T.$$ Since $u_h$ is affine on $T$, we get that $$u_h(x_{+})-u_h(x_{-})=Du_h\rvert_{T}(x_{+}-x_{-})=\rho_T |Du_h\rvert_{T}|.$$ Therefore $$\rho_T |Du_h\rvert_{T}|\leq |u_h(x_{+})|+|u_h(x_{-})|\leq 2\|u_h\|_{L^{\infty}(T)}.$$ By the regularity and quasi-uniformity conditions on the mesh, $$\rho_T\geq \frac{h_T}{\sigma}\geq \frac{\rho h}{\sigma}.$$ Hence, $$|Du_h\rvert_{T}|\leq \frac{2}{\rho_T} \|u_h\|_{L^{\infty}(T)}\leq \frac{2\sigma}{\rho} h^{-1} \|u_h\|_{L^{\infty}(T)}.$$ Since $\sigma\geq 1$ and $\rho\leq 1$, we get that $$c_1\coloneqq \frac{2\sigma}{\rho}\geq 2.$$

\textit{Step 1.} Let $x\in B_h(0)$. Since $u_h$ is $G$-Lipschitz on $B_h(0)$ we get:
\begin{equation}
\label{eq:estimate-for-G}
|u_h(x)-u_h(0)|\leq G|x|.
\end{equation} 
Then, using also \eqref{eq:integral-X1}, \eqref{eq:integral-of-X1} and \eqref{eq:c1}, we obtain:
\begin{equation*}
\begin{aligned}
J=\int_{B_h(0)} \frac{|u_h(x)-u_h(0)+u_h(0)|^N}{|x|^N} &X^N_1\left(\frac{|x|}{R_0}\right) \, \dd x\leq 2^{N-1}\int_{B_h(0)} \frac{|u_h(x)-u_h(0)|^N}{|x|^N} X^N_1\left(\frac{|x|}{R_0}\right) \, \dd x\\
&+2^{N-1} |u_h(0)|^N \int_{B_h(0)} \frac{1}{|x|^N} X^N_1\left(\frac{|x|}{R_0}\right)\, \dd x\\
&\leq 2^{N-1}\left(G^N X^N_1\left(\frac{h}{R_0}\right) |B_h(0)|+|u_h(0)|^N \frac{|\partial \BB|}{N-1} X^{N-1}_1\left(\frac{h}{R_0}\right)\right)\\
&\lesssim M^N X^N_1\left(\frac{h}{R_0}\right)+|u_h(0)|^N X^{N-1}_1\left(\frac{h}{R_0}\right).
\end{aligned}
\end{equation*}
\textit{Step 2.} Let $T_0\in\TT^1_h$ be such that $M=\|u_h\|_{L^{\infty}(T_0)}$. We claim that there exists a positive constant $\delta_0$ which depends only on $N,\sigma,\rho$ such that $$\int_{T_0\setminus B_{\delta_0 h}(0)} |u_h(x)|^N \, \dd x\geq \frac{1}{2} \int_{T_0} |u_h(x)|^N \, \dd x.$$ Indeed, for any constant $\delta\in (0,1)$, we have
\begin{equation}
\label{eq:ineq-for-T0}
\int_{T_0} |u_h(x)|^N\, \dd x\leq M^N |B_{\delta h}(0)| + \int_{T_0\setminus B_{\delta h}(0)} |u_h(x)|^N \, \dd x.
\end{equation} 
By affine equivalence with $\widehat T$, $\|u_h\|_{L^\infty(T_0)}^N\le C_{1,N} |T_0|^{-1}\int_{T_0}|u_h(x)|^N\,\mathrm dx$. Since $T_0$ contains a ball of diameter $\rho_{T_0}\ge\frac{\rho h}{\sigma}$, we have $|T_0|\ge C_{2,N} \left(\frac{\rho h}{\sigma}\right)^N$. Hence there exists a positive constant $c_2$ which depends on $N,\sigma,\rho$ such that $$\|u_h\|_{L^{\infty}(T_0)}\leq c_2 h^{-1} \|u_h\|_{L^N(T_0)}.$$ Therefore,
\begin{equation}
\label{eq:ineq-for-M}
M^N\leq c^N_2 h^{-N} \int_{T_0} |u_h(x)|^N \, \dd x.
\end{equation}
From \eqref{eq:ineq-for-T0} and $\eqref{eq:ineq-for-M}$ we get:
\begin{equation}
\int_{T_0} |u_h(x)|^N \, \dd x\leq c_3 \delta^N \int_{T_0} |u_h(x)|^N \, \dd x+\int_{T_0\setminus B_{\delta h}(0)} |u_h(x)|^N \, \dd x,
\end{equation}
for some positive constant $c_3$ which depends on $N,\sigma,\rho$. The claim is proved after choosing $\delta_0\in (0,1)$ such that $c_3\delta_0^N\leq \frac{1}{2}$. 

Next, using again \eqref{eq:ineq-for-M} we get:
\begin{equation*}
\int_{T_0\setminus B_{\delta_0 h}(0)} |u_h(x)|^N\, \dd x\gtrsim M^N h^N. 
\end{equation*}
On $T_0\setminus B_{\delta_0 h}(0)$ we have, after using Lemma \ref{lem:the-sequence-Xk}:
\begin{equation*}
X_k\left(\frac{|x|}{R_0}\right)\geq X_k\left(\frac{\delta_0 h}{R_0}\right)\geq \frac{X_k\left(\frac{h}{R_0}\right)}{a_k(1-\log \delta_0)},\ 1\leq k\leq j.
\end{equation*}
Since $\delta_0\in (0,1)$, we get that $a_2(1-\log\delta_0)\leq a_1(1-\log\delta_0)$. Recursively, since each $a_k$ is increasing, we further obtain:
\begin{equation*}
X_k\left(\frac{|x|}{R_0}\right)\geq \frac{X_k\left(\frac{h}{R_0}\right)}{a_1(1-\log \delta_0)},\ 1\leq k\leq j.
\end{equation*}
Therefore,
\begin{equation}
\label{eq:first-estimate-for-I}
I\geq \int_{T_0\setminus B_{\delta_0 h}(0)} \frac{|u_h(x)|^N}{|x|^N} X^N_1\left(\frac{|x|}{R_0}\right) X^2_2\left(\frac{|x|}{R_0}\right) \dots X^2_j\left(\frac{|x|}{R_0}\right) \, \dd x\gtrsim M^N X^N_1\left(\frac{h}{R_0}\right) X^2_2\left(\frac{h}{R_0}\right)\dots X^2_j\left(\frac{h}{R_0}\right),
\end{equation}
where we have also used the fact that $|x|<2h$, for any $x\in T_0\setminus B_{\delta_0 h}(0)$.

\textit{Step 3.}  If $|u_h(0)|\leq M X^{\frac{1}{N}}_1\left(\frac{h}{R_0}\right)$, \textit{Step 1} gives $J\lesssim M^N X^N_1\left(\frac{h}{R_0}\right)$ and then, using \eqref{eq:first-estimate-for-I}, we get that $$I\gtrsim J X^2_2\left(\frac{h}{R_0}\right)\dots X^2_j\left(\frac{h}{R_0}\right).$$

Otherwise, 
\begin{equation}
\label{eq:estimate-on-J-case2}
J\lesssim |u_h(0)|^N X^{N-1}_1\left(\frac{h}{R_0}\right).
\end{equation}
In this case, let $$\eta\coloneqq \frac{|u_h(0)|}{2Mc_1}\in \left[\frac{X^{\frac{1}{N}}_1\left(\frac{h}{R_0}\right)}{2c_1},\frac{1}{2c_1}\right],$$ where $c_1$ was defined in \eqref{eq:c1}. From \eqref{eq:estimate-for-G} and \eqref{eq:c1} we get, for any $x\in B_{\eta h}(0)$:
\begin{equation}
\label{eq:estimate-on-Betah}
|u_h(x)|\geq |u_h(0)|-G|x|\geq |u_h(0)|-c_1 M \eta\geq \frac{|u_h(0)|}{2}.
\end{equation}
Let $t_0=\log\left(\frac{R_0}{\eta h}\right)>0$ and consider the shell $t\in\left[t_0,t_0+X^{-1}_1\left(\frac{h}{R_0}\right)\right]$. Since $$t_0+X^{-1}_1\left(\frac{h}{R_0}\right)\leq \tilde{c}X^{-1}_1\left(\frac{h}{R_0}\right),$$ for $h<<1$ and for some constant $\tilde{c}> 1$ (for example, one can take $\tilde{c}=3$), we get, for $t\in\left[t_0,t_0+X^{-1}_1\left(\frac{h}{R_0}\right)\right]$
\begin{equation*}
X_1(e^{-t})=\frac{1}{1+t}\geq \frac{1}{1+t_0+X^{-1}_1\left(\frac{h}{R_0}\right)}\geq \frac{1}{1+\tilde{c} X^{-1}_1\left(\frac{h}{R_0}\right)}\geq \frac{X_1\left(\frac{h}{R_0}\right)}{2\tilde{c}},
\end{equation*}
where we have used also the fact that $X_1\left(\frac{h}{R_0}\right)\leq 1<\tilde{c}$. From Lemma \ref{lem:the-sequence-Xk}, the fact that $a_2(2\tilde{c})\leq a_1(2\tilde{c})$ and the fact that each $a_k$ is increasing, we obtain: $$X_k(e^{-t})\geq \frac{X_k\left(\frac{h}{R_0}\right)}{a_k(2\tilde{c})}\geq \frac{X_k\left(\frac{h}{R_0}\right)}{a_1(2\tilde{c})}, \ \text{for any } 2\leq k\leq j\ \text{and any } t\in\left[t_0,t_0+X^{-1}_1\left(\frac{h}{R_0}\right)\right].$$
Using also \eqref{eq:estimate-on-Betah} we get:
\begin{equation}
\label{eq:estimate-on-I-case2}
\begin{aligned}
I&\geq \int_{B_{\eta h}(0)\setminus B_{\frac{\eta h^2}{e R_0}}(0)} \frac{|u_h(x)|^N}{|x|^N} X^N_1\left(\frac{|x|}{R_0}\right) X^2_2\left(\frac{|x|}{R_0}\right) \dots X^2_j\left(\frac{|x|}{R_0}\right) \, \dd x\\
&\gtrsim |u_h(0)|^N X^N_1\left(\frac{h}{R_0}\right) X^2_2\left(\frac{h}{R_0}\right) \dots X^2_j\left(\frac{h}{R_0}\right) \int_{B_{\eta h}(0)\setminus B_{\frac{\eta h^2}{e R_0}}(0)} \frac{1}{|x|^N} \, \dd x\\
&\gtrsim |u_h(0)|^N X^{N-1}_1\left(\frac{h}{R_0}\right) X^2_2\left(\frac{h}{R_0}\right) \dots X^2_j\left(\frac{h}{R_0}\right).
\end{aligned}
\end{equation}
The proof of the lemma in this case is finished after combining \eqref{eq:estimate-on-J-case2} and \eqref{eq:estimate-on-I-case2}.\end{proof}

\begin{lemma}
\label{lem:D2u-norm-bound}
The following bound holds for the $\dot{W}^{2,N}(\Omega)$-norm of the function $u_\eps$:
\begin{equation}
\label{eq:estimate-for-D2-for-ueps}
\|u_\eps\|^N_{\dot{W}^{2,N}(\Omega)}\lesssim (\log|\log \eps|)^{N\alpha+1} e^{N(L_\eps)^2}.
\end{equation}
\end{lemma}
\begin{proof}
Since $u_\eps$ vanishes inside $\overline{B}_{r_\eps}(0)$ and outside $B_{\frac{1}{2}}(0)$, we get that 
 \begin{equation}
\label{eq:equality-for-D2-for-ueps}
\int_{\Omega} |D^2 u_\eps(x)|^N \, \dd x=\int_{B_{\frac{1}{2}}(0)\setminus \overline{B}_{r_\eps}(0)} |D^2 u_\eps(x)|^N \, \dd x.
\end{equation}
Further, we will use that, for a $C^2(\RR^N)$ radial function $v(x)=v(|x|)=v(r)$,
\begin{equation}
\label{eq:D2-for-radial}
|D^2 v(x)|^2=(v''(r))^2+(N-1)\left(\frac{v'(r)}{r}\right)^2.
\end{equation}
We will treat three cases:\\
\vspace{0.1cm}

\textit{Case a.} $|x|\in [\eps,C_0]$, where $C_0\coloneqq e^{1-e^{\frac{N\alpha}{N-1}}}<\frac{1}{4}$\\
\vspace{0.3cm}

In this case, $\psi(|x|)=\eta_\eps(x)=1$ and then $$u_\eps(x)=\tilde{u}_1(x)=\left(\log\left(\frac{eR_0}{|x|}\right)\right)^{\frac{N-1}{N}} \left(\log\left(\log\left(\frac{eR_0}{|x|}\right)\right)\right)^{\alpha}.$$
We get that 
\begin{equation}
\label{eq:first-derivative-u1}
u'_\eps(r)=-\frac{1}{r}\left(\log\left(\frac{eR_0}{r}\right)\right)^{-\frac{1}{N}} \left(\log\left(\log\left(\frac{eR_0}{r}\right)\right)\right)^{\alpha-1}\left[\frac{N-1}{N}\log\left(\log\left(\frac{eR_0}{r}\right)\right)+\alpha\right]
\end{equation}
and 
\begin{equation}
\label{eq:second-derivative-u1}
u''_\eps(r)=\frac{1}{r^2}\left(\log\left(\frac{eR_0}{r}\right)\right)^{-\frac{N+1}{N}} \left(\log\left(\log\left(\frac{eR_0}{r}\right)\right)\right)^{\alpha-2} w(r),
\end{equation}
where
\begin{equation}
\label{eq:expression-for-w}
\begin{aligned}
w(r)\coloneqq& \log\left(\frac{eR_0}{r}\right) \log\left(\log\left(\frac{eR_0}{r}\right)\right) \left[\frac{N-1}{N}\log\left(\log\left(\frac{eR_0}{r}\right)\right)+\alpha\right]\\
&-\frac{1}{N} \log\left(\log\left(\frac{eR_0}{r}\right)\right) \left[\frac{N-1}{N}\log\left(\log\left(\frac{eR_0}{r}\right)\right)+\alpha\right]\\
&+(\alpha-1) \left[\frac{N-1}{N}\log\left(\log\left(\frac{eR_0}{r}\right)\right)+\alpha\right]+\frac{N-1}{N}\log\left(\log\left(\frac{eR_0}{r}\right)\right).
\end{aligned}
\end{equation}
Since $\alpha\geq 1$, $\log\left(\frac{eR_0}{r}\right)\geq e^{\frac{N\alpha}{N-1}}>1\geq \frac{1}{N-1}$ and $\log\left(\log\left(\frac{eR_0}{r}\right)\right)\geq \frac{N\alpha}{N-1}>1$, we get:
\begin{equation*}
\begin{aligned}
w(r)&\geq \frac{N-1}{N} \left(\log\left(\log\left(\frac{eR_0}{r}\right)\right)\right)^2 \left[\log\left(\frac{eR_0}{r}\right)-\frac{1}{N}\right]\\
&\geq \frac{N-1}{N^2}  \left(\log\left(\log\left(\frac{eR_0}{r}\right)\right)\right)^2 \log\left(\frac{eR_0}{r}\right)>0.
\end{aligned}
\end{equation*}
and 
\begin{equation*}
w(r)\leq \left[\frac{2(N-1)}{N}+\frac{2(\alpha-1)(N-1)}{N}+\frac{N-1}{N}\right] \log\left(\frac{eR_0}{r}\right) \left(\log\left(\log\left(\frac{eR_0}{r}\right)\right)\right)^2.
\end{equation*}
Therefore, 
\begin{equation*}
u''_\eps(r)\sim\frac{1}{r^2} \left(\log\left(\frac{eR_0}{r}\right)\right)^{-\frac{1}{N}} \left(\log\left(\log\left(\frac{eR_0}{r}\right)\right)\right)^{\alpha}.
\end{equation*}
Using again the fact that $\log\left(\log\left(\frac{eR_0}{r}\right)\right)\geq \frac{N\alpha}{N-1}>1$, we obtain the same bound for $\left|\frac{u'_\eps(r)}{r}\right|$ i.e.
\begin{equation*}
\left|\frac{u'_\eps(r)}{r}\right|\sim \frac{1}{r^2} \left(\log\left(\frac{eR_0}{r}\right)\right)^{-\frac{1}{N}} \left(\log\left(\log\left(\frac{eR_0}{r}\right)\right)\right)^{\alpha}.
\end{equation*}
Using \eqref{eq:D2-for-radial} we get that 
\begin{equation*}
|D^2 u_\eps(x)|\sim \frac{1}{|x|^2} \left(\log\left(\frac{eR_0}{|x|}\right)\right)^{-\frac{1}{N}} \left(\log\left(\log\left(\frac{eR_0}{|x|}\right)\right)\right)^{\alpha}.
\end{equation*}
Consequently,
\begin{equation}
\label{eq:D2-first-case}
\begin{aligned}
\int_{\overline{B}_{C_0}(0)\setminus B_{\eps}(0)} |D^2 u_\eps(x)|^N \, \dd x&\sim \int_{\eps}^{C_0} \frac{1}{r^{N+1}} \left(\log\left(\frac{eR_0}{r}\right)\right)^{-1} \left(\log\left(\log\left(\frac{eR_0}{r}\right)\right)\right)^{N\alpha} \, \dd r\\
&\lesssim \frac{1}{\eps^N} \int_{\eps}^{C_0} \frac{1}{r} \left(\log\left(\frac{eR_0}{r}\right)\right)^{-1} \left(\log\left(\log\left(\frac{eR_0}{r}\right)\right)\right)^{N\alpha} \, \dd r\\
&\lesssim \frac{\left(\log|\log \eps|\right)^{N\alpha+1}}{\eps^N}.
\end{aligned}
\end{equation}
\textit{Case b.} $|x|\in (C_0,\frac{1}{2})$\\
\vspace{0.3cm}

In this case, $$r,\log\left(\frac{eR_0}{r}\right),\log\left(\log\left(\frac{eR_0}{r}\right)\right)\sim 1,$$ and $$|\psi(r)|,|\psi'(r)|,|\psi''(r)|\lesssim 1.$$ Using \eqref{eq:D2-for-radial} we obtain that $|D^2 u_\eps(x)|\lesssim 1$ and then
\begin{equation}
\label{eq:D2-second-case}
\int_{B_{\frac{1}{2}}(0)\setminus \overline{B}_{C_0}(0)} |D^2 u_\eps(x)| ^N \, \dd x \lesssim 1.
\end{equation}
\textit{Case c.} $|x|\in (r_\eps,\eps)$\\
\vspace{0.3cm}

In this case, $\psi(r)=1$ and $\log\left(\log\left(\frac{eR_0}{r}\right)\right)\sim \log|\log\eps|$.\\
Then $$u_\eps(x)=\eta_\eps(x)\tilde{u}_1(x),$$ where $$\tilde{u}_1(r)\sim \left(\log\left(\frac{eR_0}{r}\right)\right)^{\frac{N-1}{N}} \left(\log|\log\eps|\right)^{\alpha}.$$ Thus,
$$u'_\eps(r)=\eta'_\eps(r)\tilde{u}_1(r)+\eta_\eps(r) \tilde{u}'_1(r)$$ and $$u''_\eps(r)=\eta''_\eps(r)\tilde{u}_1(r)+2\eta'_\eps(r)\tilde{u}'_1(r)+\eta_\eps(r)\tilde{u}''_1(r),$$
where: $$|\eta_\eps(r)|\leq 1,$$
 $$|\eta'_\eps(r)|\lesssim \frac{1}{r \log\left(\frac{eR_0}{r}\right) \log|\log\eps|},$$ 
and $$|\eta''_\eps(r)|\lesssim \frac{1}{r^2 \log\left(\frac{eR_0}{r}\right)\log|\log\eps|}.$$

Recalling that, in \textit{Case a.}, $u_\eps(x)=\tilde{u}_1(x)$ and using \eqref{eq:first-derivative-u1}, \eqref{eq:second-derivative-u1} and \eqref{eq:expression-for-w}, we get that $$|\tilde{u}'_1(r)|\sim \frac{1}{r} \left(\log\left(\frac{eR_0}{r}\right)\right)^{-\frac{1}{N}} \left(\log|\log\eps|\right)^{\alpha}$$ and $$|\tilde{u}''_1(r)|\sim \frac{1}{r^2}  \left(\log\left(\frac{eR_0}{r}\right)\right)^{-\frac{1}{N}} \left(\log|\log\eps|\right)^{\alpha}.$$ Therefore,
$$\left|\frac{u'_\eps(r)}{r}\right|,|u''_\eps(r)|\lesssim \frac{1}{r^2} \left(\log\left(\frac{eR_0}{r}\right)\right)^{-\frac{1}{N}} \left(\log|\log\eps|\right)^{\alpha}$$ and then, $$|D^2 u_\eps(x)|\lesssim \frac{1}{|x|^2} \left(\log\left(\frac{eR_0}{|x|}\right)\right)^{-\frac{1}{N}} \left(\log|\log\eps|\right)^{\alpha}.$$ Consequently,
\begin{equation}
\label{eq:D2-third-case}
\begin{aligned}
\int_{B_\eps(0)\setminus \overline{B}_{r_\eps}(0)} |D^2 u_\eps(x)|^N \, \dd x&\lesssim\left(\log|\log\eps|\right)^{N\alpha} \int_{r_\eps}^{\eps} \frac{1}{r^{N+1}\log\left(\frac{eR_0}{r}\right)} \, \dd r\\
&\lesssim \left(\log|\log\eps|\right)^{N\alpha} (r_\eps)^{-N} \int_{r_\eps}^{\eps} \frac{1}{r\log\left(\frac{eR_0}{r}\right)} \, \dd r\\
&\lesssim \left(\log|\log\eps|\right)^{N\alpha+1} e^{N(L_\eps)^2}. 
\end{aligned}
\end{equation}
The estimate in \eqref{eq:estimate-for-D2-for-ueps} follows from \eqref{eq:equality-for-D2-for-ueps}, \eqref{eq:D2-first-case}, \eqref{eq:D2-second-case} and \eqref{eq:D2-third-case}.
\end{proof}

\subsection*{Acknowledgements}
The author wishes to thank her PhD Advisor, C.S. I Dr. Ioan-Liviu Ignat for the support he gave her. The author was partially supported by a scholarship of the SCOSAAR. This article is based upon work from COST Action 24122 mSPACE, supported by COST (European Cooperation in Science and Technology), www.cost.eu.

\subsection*{AI Disclosure}
The author used Claude Opus 5.5, which suggested the use of Lemmas \ref{lem:the-sequence-Xk} and \ref{lem:estimates-for-uh} and also the choice of the function $f$ in the proof of the upper bound. The author also used Claude Opus 5.5 for proofreading. After using this tool, the author reviewed and edited the content as needed. The author takes full responsibility for the content of the publication.
\printbibliography
\end{document}